\documentclass[11pt]{amsart}
\usepackage{amssymb}
\usepackage{amsfonts}
\usepackage{amsmath}
\usepackage{graphicx}
\usepackage{xcolor}
\usepackage{amsmath}
\usepackage{mathrsfs}
\usepackage{stmaryrd}
\usepackage{epsfig,color}
\usepackage{blindtext}
\usepackage{enumerate}
\usepackage{hyperref}
\usepackage{url}
\usepackage{bbm}
\usepackage{nicefrac,mathtools}
\usepackage{bm}   
\usepackage{tabularx}
\DeclareGraphicsExtensions{.pdf,.jpeg,.png}
\usepackage{epstopdf}
\usepackage{cancel} 
\usepackage[normalem]{ulem} 
\usepackage{verbatim} 
\usepackage{scalerel}
\usepackage{enumitem}
\usepackage{tikz-cd}

\usepackage{color}
\usepackage[msc-links, lite]{amsrefs}
\usepackage{geometry}
\usepackage{stackengine,scalerel}

\newtheorem{theorem}{Theorem}[section]

\newtheorem{problem}{Problem}
\newtheorem*{theoremA}{Theorem A}

\newtheorem{proposition}[theorem]{Proposition}
\newtheorem{lemma}[theorem]{Lemma}

\theoremstyle{definition}
\newtheorem{definition}[theorem]{Definition}
\theoremstyle{remark}
\newtheorem{remark}[theorem]{Remark}

\numberwithin{equation}{section}

\newcommand{\dv}{\mathrm{div}}

\newcommand{\mf}{\mathbf}
\newcommand{\mb}{\mathbb}
\newcommand{\mc}{\mathcal}
\newcommand{\ms}{\mathscr}

\newcommand{\mr}{\mathrm}
\newcommand{\oli}{\overline}

\newcommand{\wti}{\widetilde}

\newcommand{\Area}{\mathrm{Area}}

\newcommand{\rom}[1]{\expandafter\romannumeral #1}
\newcommand{\Rom}[1]{\uppercase\expandafter{\romannumeral #1}}

\title[Existence of four minimal spheres]{Existence of four embedded minimal spheres in $S^3$ with an arbitrary metric}

\author{Zhichao Wang}
\address{Shanghai Center for Mathematical Science, 2005 Songhu Road, Fudan University, Shanghai, 200438, China}
\email{zhichao@fudan.edu.cn}

\author{Xin Zhou}
\address{Department of Mathematics, 531 Malott Hall, Cornell University, Ithaca, NY 14853, USA}
\email{xinzhou@cornell.edu}

\begin{document}
\begin{abstract}
    This is a report of an AI-assisted work. 
    It is proved that $S^3$ endowed with an arbitrary Riemannian metric $g$ admits at least four embedded minimal spheres, thereby completely resolving S. T. Yau's Four Minimal Spheres Conjecture. The proof is based on an iterative scheme of relative min-max constructions first developed by the authors in \cite{wang2026existenceembeddedminimalspheres}.
\end{abstract}

\maketitle

\section{Introduction}

In 1982, S. T. Yau posed the following problem \cite{Yau82}: 
\begin{problem}[\cite{Yau82}*{Problem 89}]\label{prob}
Prove that there are four distinct embedded minimal spheres in any (Riemannian) manifold diffeomorphic to $S^3$ (the 3-dimensional sphere).  
\end{problem}

Let $(S^3, g)$ denote an arbitrary Riemannian manifold diffeomorphic to $S^3$. In this paper, a resolution of the above problem will be reported: 

\begin{theoremA}
    There exist at least four distinct embedded minimal spheres in $(S^3, g)$. 
\end{theoremA}

Here are some historical remarks about this problem. Shortly after Yau posed this problem, Simon--Smith \cite{Smith82} proved the existence of at least one embedded minimal sphere in any $(S^3, g)$, using a variant of the min-max theory for minimal hypersurfaces by Almgren \cites{Alm62,Alm65} and Pitts \cite{Pi}; (see also \cite{SS} and \cite{Colding-DeLellis03}). Branched immersed minimal spheres were obtained earlier by Sacks--Uhlenbeck \cite{Sacks-Uhlenbeck81} via a min-max theory for harmonic maps; (see also \cite{Colding-Minicozzi08b}).

The issue of integer multiplicity was a major difficulty for the existence of more minimal spheres. For metrics with positive Ricci curvature, White \cite{Whi91} used degree-theoretic methods to obtain the existence of at least two embedded minimal spheres, and at least four when the metric is sufficiently close to the round metric. Haslhofer--Ketover \cite{HK19} proved the existence of at least two embedded minimal spheres for bumpy metrics by showing that the second width has multiplicity one.

The authors \cite{wangzc2023existenceFour} proved a multiplicity-one theorem for the Simon--Smith min-max theory, resolving Yau's conjecture for $(S^3, g)$ when $g$ has positive Ricci curvature or when $g$ is bumpy, using the regularity results established by Sarnataro--Stryker \cite{SS23} and the authors \cite{Wang-Zhou-C11-2023}. Very recently, the authors extended further proved the existence of at least two embedded minimal spheres for all Riemannian 3-spheres. 

There were also other recent extensive development of the Almgren--Pitts min-max theory \cites{MN14, LMN16, MN17, IMN17, MNS17, Song18, Zhou19, MN18} and the Simon--Smith min-max theory \citelist{\cite{chu-Li-tori}\cite{chu-all-genus}\cite{Li-W-X-lens}\cite{Chu-Li-Wang-genus}\cite{Chu-Li-Wang-enumerative}\cite{li-Wang-tori}\cite{WWZ-S4}\cite{Liokomovich-Ketover23}\cite{AMN-rigidity}}.

\subsection*{Ideas of the proof}

Based on known results and arguments in \cite{wangzc2023existenceFour, wang2026existenceembeddedminimalspheres}, one may assume that there are at most three distinct embedded minimal spheres $\Sigma_A$, $\Sigma_B$ and $\Sigma_C$, with area denoted by $A\leq B\leq C$, in $(S^3, g)$, such that they intersect with each other pairwise. One can follow a similar way to conduct inductive relative min-max constructions as in \cite{wang2026existenceembeddedminimalspheres}. 
Starting with $\Sigma = \Sigma_A$ and its mean convex foliation $\{\Sigma_t\}_{-1\leq t \leq 1}$, one can construct a $k$-parameter family (parametrized in the upper hemisphere $S^k_+$) $\{\Sigma_x\}_{x\in S^k_+}$ of spheres in $(S^3, g)$ as \cite{wang2026existenceembeddedminimalspheres} by adding necks to parallel spheres in $\{\Sigma_t\}_{-1\leq t \leq 1}$. Here one can parameterize $S^k$ using degree $k$-polynomials. By varying the position of the necks, one can add two more parameters in $S^2$. A key new observation is that part of the boundary in $S^k_+$ (after rotating the neck positions in $S^2$) can be identified as un-oriented spheres. After identification, one can introduce an inductive sequence of min-max constructions with widths $\{\mf L_j\}$ as \cite{wang2026existenceembeddedminimalspheres} such that, in the $j$-th stage, the maximum area on the boundary of the parameter space is around $(j-3)A$. This is a significant improvement compared to \cite{wang2026existenceembeddedminimalspheres}, where the maximum area on the boundary is around $(j-1)A$. Heuristically, this improvement together with the fact that $\mf L_k$ is sublinear \cite[\S 4]{wang2026existenceembeddedminimalspheres} provides a mechanism to allow the min-max widths to jump three exceptional times which are not of the pattern $iA \to (i+1)A$. After applying a Lusternik–Schnirelmann type argument, one can show that the relative widths are still strictly increasing (under the assumption of existence of only finitely many embedded minimal spheres). By a counting argument, there must exist three jumps $\mf L_{j-1} \to \mf L_j$ satisfying $\mf L_j - \mf L_{j-1}< A$. One can also show that if the jump is strictly less than $A$, then the corresponding min-max minimal sphere can be chosen to have multiplicity one, again by a Lusternik–Schnirelmann type argument, which would give the other three embedded minimal spheres. This latter argument uses a deformation procedure similar to those used in \cite{MN18} and \cite{li-Wang-tori}. 

\medskip

During the preparation of this report, the authors noted an arXiv preprint arXiv:2612.20999 claiming the same conclusion. 

\subsection*{AI usage} GPT 6.3 Astra was initially used to carry out some unfinished approaches of the authors to go from the existence of two minimal spheres to three minimal spheres. The key identification observation was obtained there. After the two-to-three step was worked out, GPT was able to continue to complete the remaining constructions.

\subsection*{Github repository}
An exposition of the full detailed proof is in the repository
\[\text{\url{https://github.com/xinzhou02/FourSphere}.}\]

\section{An initial family of spheres}

In this section, the concatenated construction of $k$-parameter families in \cite{wang2026existenceembeddedminimalspheres} will be re-parametrized using polynomials.

Let $\Sigma_A$ be the embedded stable minimal sphere with an expanding neighborhood with the small area $A$. Then $S^3$ admits a foliation
\[
\{\Sigma_t\}_{-1\leq t\leq 1},
\quad \Sigma_0=\Sigma, \quad \Sigma_{\pm1} = \text{points}.
\]
The foliation can be written as a map 
\[
F:S^2\times [-1,1] \longrightarrow S^3,
\qquad \Sigma_t=F(S^2,t).
\]
Denote $A(t) = \Area(\Sigma_t)$, then
\[ A(t) \leq A,\quad \text{with } ``=" \text{ only if } t = 0.  \]

Let
\[
    P(t)=a_0+a_1t+\cdots+a_kt^k
\]
be a nonzero polynomial with coefficients $(a_0,\cdots, a_k)\in \mb S^k$, i.e.
\[
\sum_{i=0}^k a_i^2=1.
\]
Consider the region
\[
\Omega_P=\bigcup_{P(t)>0}\Sigma_t.
\]
Its boundary in the open product $F\big(S^2\times(-1,1)\big)$ consists of the leaves with orientations corresponding to sign-changing roots of $P$.

Thus
\[
\mc H^2(\partial\Omega_P)
\leq
\sum_{P(t_i)=0}A(t_i)
\leq kA.
\]
The difficulty is that this boundary can be disconnected.

One must replace it with a connected embedded sphere by adding connecting necks as in \cite{wang2026existenceembeddedminimalspheres}.
For $u\in \mb S^2$, define
\[
z_u(x)=\frac{1+x\cdot u}{2}.
\]
The level sets of $z_u$ are latitude circles in $\mb S^2$ perpendicular to $u$. Let $Y_\varepsilon(t)$ be a smooth approximation of $\mathbf 1_{\{P(t)>0\}}$
with values strictly between zero and one. Define the annulus
\[
\Gamma_{P,u,\varepsilon}
=
\left\{(x,t)\in S^2\times (-1, 1):\, z_u(x)=Y_\varepsilon(t)\right\},
\]
which can be capped to be a sphere.  The region on one side of it is
\[
\Omega_{P,u,\varepsilon}
=
\{z_u(x)<Y_\varepsilon(t)\}.
\]
Geometrically, near each sign-changing root, the latitude goes across almost an entire leaf. Between consecutive roots, the latitude is close to one pole of the sphere, producing a thin connecting neck.

Let $\ms X$ and $\ms B$ be the spaces of embedded spheres and balls bounded by embedded spheres, respectively. Let
\[
    p:\ms B\longrightarrow\ms X
\]
be the natural double cover.

For $\Omega \in \ms B$, let $T\Omega= \mb S^3\setminus \oli{\Omega}$. Set
\[
    d=1+T.
\]
One has
\[
d^2=0, \qquad p_\#d=0,
\qquad
\ker p_\#=\operatorname{im}d.
\]

Define  $\Phi_\varepsilon:  \mb S^k\times \mb S^2\to \ms B$ by 
\[
     \Phi_\varepsilon (a,u) = \Omega_{P_a,u,\varepsilon}.
\]
The key property is  
\[
\Phi_\varepsilon(-a,-u)
=
T\Phi_\varepsilon(a,u).
\]

\section{Chains of spheres and min-max widths}

\subsection{Construction of chains}
Denote the $k$-dimensional upper hemisphere by 
\[
E_k=\left\{(a_0,\ldots,a_k)\in \mb S^k:a_k\geq0\right\},
\]
where each coordinate represents the associated polynomial
\[
P(t)=a_0+a_1t+\cdots+a_kt^k.
\]
$E_{k-1}$ can be naturally embedded in $S^k$ by adding a zero as the last coordinate.

Similarly, consider the following subsets of $S^2$:
\begin{gather*}
v_0=\{(1,0,0)\},\\
v_1=\{(x,y,0)\in \mb S^2:y\geq0\},\\
v_2=\{(x,y,z)\in \mb S^2:z\geq0\}.
\end{gather*}
Denote by \(\mathcal R\) and \(V\) the antipodal points reversing maps on $S^k$ and $S^2$ 
respectively. Thus, one has
\[
\partial E_i=E_{i-1}+\mathcal R E_{i-1}, \qquad \partial v_i=v_{i-1}+Vv_{i-1},
\]
where one can identify $\partial E_{i-1}$ with $\partial (\mc R E_{i-1})$, and $\partial v_{i-1}$ with $\partial (V v_{i-1})$.

\medskip

For $j\leq k$, define the {\em $j$-th parameter space}, as a subset of $E_k\times S^2$, by
\[
C_j= (E_j\times v_0) \underset{\mathcal R E_{j-1}\times v_0}{\cup}(\mathcal R E_{j-1}\times v_1) \underset{E_{j-2}\times v_1}{\cup}(E_{j-2}\times v_2).
\]
The two gluing places are compatible on the common corner \(E_{j-2}\times v_0\). Then 
\[
\partial C_{i} = (1+\mathcal RV)C_{i-1} + \mathcal RE_{i-3}\times \mb S^2.
\]

\medskip

Denote the {\em chain of spheres} by
\[
G_j=(\Phi_\varepsilon)_\#C_j.
\]
Then
\[
\partial G_{i}=dG_{i-1}+W_{i-1},
\]
where
\[
W_{i-1}=(\Phi_\varepsilon)_\# \left(\mathcal RE_{i-3}\times S^2\right).
\]

\medskip

The following estimates of area are ready to check:

\begin{equation}\label{eq:uniform bounded by j times}
\mc H^2(p_\#\Omega)\leq jA+o(1),\quad \forall \Omega\in G_j. 
\end{equation}
\begin{equation}\label{eq:boundary bounded by j-3}
\mc H^2(p_\#\Omega)\leq (j-3)A+o(1),\quad \forall \Omega\in W_{j-1}.
\end{equation}

\begin{remark}
    Compared with the family of spheres used \cite{wang2026existenceembeddedminimalspheres}, the main new ingredient is the natural gluing of part of the boundaries in the family $\partial G_j$. As a result, the boundary maximum area are controlled by $(j-3)A+o(1)$, which was only $(j-1)A+o(1)$ in \cite{wang2026existenceembeddedminimalspheres}. This improvement will play a key role in finding the four minimal spheres.
\end{remark}

\subsection{Min-max widths}
Define the first space of chains of spheres:
\[
\mathcal A_1 =
\{c: \text{1-dim chain in $\ms B$ with } \partial c=d\Omega \text{ for some } \Omega\in \ms B\},
\]
i.e., $c\in \mc A_1$ gives a classical Almgren-Pitts 1-sweepout.

The {\em first width} is
\[
\mf L_1:=\inf_{c\in\mathcal A_1}\sup\{\mc H^2(S^2); S^2\in p_\#c\}.
\]
Clearly, $\mf L_1=A$.

\begin{definition}
Suppose that $\mf L_i>(i-2)A$. Suppose $\beta_i\in (0,\mf L_i)$ is such that for any embedded minimal sphere $\Sigma$, and any integer $m$,  
\[
    m\mc H^2(\Sigma) \notin [\beta_i, \mf L_i).
\]
Then define the $(i+1)$-th space of chains of spheres:
\[
\mathcal A_{i+1} = 
\left\{
c:\,
\begin{aligned}
    & \text{{$(i+1)$}-dim chain in $\ms B$ with } \partial c=dc_i+e,\\
    & \text{where } c_i\in\mathcal A_i,\, e \text{ is an $i$-dim chain in $\ms B$}\\
    & \text{satisfying: }\quad \mc H^2(S)\leq\beta_i,\, \forall S\in p_\#e
\end{aligned}
\right\},
\]
and the {\em $(i+1)$-th width}
\[
   \mf L_{i+1}:= \inf_{c\in\mathcal A_{i+1}}\sup\{\mc H^2(S); S\in p_\#c\}.
\]
\end{definition}
Clearly one has 
\[ \mf L_{i+1}\geq \mf L_i. \]

\begin{remark}
Note that by the assumption there are only three embedded minimal spheres, $\beta_i$ always exists, and $G_{i+1}\in \mc A_{i+1}\neq \emptyset$. In particular, the sequence $\mf L_i$ can only stop until $\mf L_k\leq (k-2)A$ for some $k$. 
\end{remark}

\section{Lusternik–Schnirelmann theory}
In this section, some Lusternik–Schnirelmann type results are collected. 

By the construction of $G_i$, one also has that for sufficiently large $i$, (see \cite[\S 4]{wang2026existenceembeddedminimalspheres})
\[
    \mc H^2(p_\#\Omega)< (i-2) A , \quad \forall\, \Omega\in G_i. 
\]
Thus there exist 
\begin{equation}\label{eq:i-2}
    \{\mc A_i\}_{i=1}^k  \text{ and }  A=\mf L_1\leq \mf L_2\leq \cdots\leq  \mf L_k<(k-2) A.
\end{equation}

\begin{proposition}\label{prop:1st L-S}
    For all $2\leq i\leq k$, there holds $\mf L_{i-1}< \mf L_i$.
\end{proposition}
\begin{proof}(Sketch.)
Suppose on the contrary that $\mf L_{i-1}=\mf L_i(=:L)$. Let $\beta<\mf L_{i-1}$ be the constant in the definition of $\mc A_i$. Then for any embedded minimal sphere $\Sigma'$, there holds
\[
    m\mc H^2(\Sigma') \notin [\beta,L) 
\]

Fix $\eta\in(0, L-\beta)$ small enough. Given $\epsilon>0$, take $c\in \mc A_i$ such that
\[
   \mf L_i\leq  \sup_{S\in p_\#c}\mc H^2(S) < \mf L_i+\epsilon.
\]
Then there exist $c'\in \mc A_{i-1}$ such that
$\partial c= d c' + e$ and $\mc H^2(S)\leq \beta$ for all $S\in p_\# e$. Let $H\subset c$ be union of $i$-cells $\Delta$ (after possibly refining) such that $\exists \Omega\in \Delta$ with $\mc H^2(p_\# \Omega) >  L-\eta$. Then one can take $\wti c\in \mc A_{i-1}$ disjoint from $H$, which gives a contradiction. 
\end{proof}

\begin{proposition}\label{prop:2nd L-S}
Suppose that $\mf L_{j}-\mf L_{j-1}<A$. Then there exists an embedded minimal sphere $\Gamma$ such that $\mf L_j=\mc H^2(\Gamma)$, that is the min-max sphere associated with $\mf L_j$ has multiplicity one.
\end{proposition}
\begin{proof}
Suppose on the contrary that for some degenerate-stable minimal sphere $\Sigma$,
\[
\mf L_j = m \mc H^2(\Sigma)
\]
and
\[
(m-1)\mc H^2(\Sigma)<\beta_{j-1} < \mf L_{j-1}<m\mc H^2(\Sigma).
\]
Denote $P = \mc H^2(\Sigma)$. Given $\epsilon>0$, take $c\in \mc A_i$ such that
\[
   \mf L_j\leq  \sup_{S\in p_\#c}\mc H^2(S) < \mf L_j+\epsilon.
\]
Then there exist $c'\in \mc A_{j-1}$ such that
$\partial c= d c' + e$ and $\mc H^2(S)\leq \beta_{j-1}$ for all $S\in p_\# e$. By \cite{wangzc2023existenceFour}*{Theorem 7.3, Step 1}, one can assume that any $S\in p_\#c$ whose area is close to $mP$ will be very close to $m[\Sigma]$ as varifolds.

Let $H\subset c$ be union of $j$-cells $\Delta$ (after possibly refining) such that $\exists \Omega\in \Delta$ with $\mc H^2(p_\# \Omega) > \mf L_j-\eta$. Then for $S\in p_\# \partial H$, there holds 
\[
\mc H^2(S)\leq \mf L_j - \eta = mP - \eta.
\]
By Proposition \ref{prop:demormation family}, one can deform this family to have area bounded from above by $(m-1)P+\delta<\beta_{j-1}$. By removing $H$ from $c$ and adding this homotopy, we obtain $\wti c$. Then for $S\in p_\#(\partial \wti c-\partial c)$, $\mc H^2(S) <\beta_{j-1}$, which implies that $\wti c\in \mc A_j$. However, by the definition of $\wti c$, there holds 
\[
    \mc H^2(S) < mP- \delta, \quad \forall S\in p_\#(\wti c).
\]
This gives a contradiction.
    
    \end{proof}

\begin{proof}[Proof of Theorem A]
    Using $\mf L_k < (k-2)A$ by \eqref{eq:i-2} and Proposition \ref{prop:1st L-S}, one can find at least three pairs $(\mf L_{j-1}, \mf L_j)$ such that $\mf L_j - \mf L_{j-1}<A$. By Proposition \ref{prop:2nd L-S}, these three $\mf L_j$ must correspond to three distinct embedded minimal spheres, a contradiction. 
\end{proof}

\appendix

\section{A deformation procedure}
Recall the following setup. Let $\Sigma$ be an embedded stable minimal sphere with an expanding neighborhood, and its neighborhood admits a foliation
\[
\{\Sigma_t\}_{-d<t<d},
\qquad \Sigma_0=\Sigma.
\]
One may assume that $\Sigma_t$ is obtained by normal geodesic flow, so the metric $g$ can be locally written as
\[
g=a(x,t)^2\mr dt^2+ h_t.
\]

For sufficiently small $\rho>0$, choose a smooth even function $\lambda_\rho:\mb R\to [1,\infty)$
such that
\[
\lambda_\rho(t)=1,\,  \text{ for }|t|\leq\rho
\text{ and } |t|\geq 3\rho,
\]
and
\[
\lambda_\rho'(t)\geq 0,\, \text{ for } \rho\leq t\leq2\rho.
\]
Consider the deformed metric
\[
    g_\rho =a(x,t)^2\lambda_\rho(t)^2\mr dt^2+h_t.
\]
Outside the collar, set $g_\rho=g$.

\begin{lemma}\label{lem:deform metric}
Let $\Sigma$ be an embedded degenerate-stable minimal sphere in $(S^3,g)$. Suppose that every embedded minimal two sphere intersects $\Sigma$.
Then given any $\Lambda>0$, there exists $D>0$ such that for the above function $\lambda_\rho$
with
\[
\int_0^{2\rho}\lambda_\rho(t)\,\mr dt>D,
\]
$\Sigma$ is the unique embedded minimal sphere in $(S^3,g_\rho)$ which has area less than $\Lambda$.
\end{lemma}
\begin{proof}(Sketch.)
We first take $\rho$ small enough such that any embedded minimal sphere with area bounded by $\Lambda$ will intersect $S^3\setminus \cup_{t\in(-\rho,\rho)}\Sigma_t$. Now suppose there exists an embedded minimal sphere $S$ in $(S^3, g_\rho)$ with area bounded by $\Lambda$ which is not $\Sigma$. Using the vector field $s\partial_s$ in the first variation formula, one can see that
\[
    \int_{S} |\nabla s|^2\,\mr d\mc H^2 = -\int_{S} s\dv \partial s \leq Cd^4,
\]
where $d$ is the maximum distance from $S$ to $\Sigma$, and the fourth order term comes from the degeneracy of $\Sigma$. However, the left-hand-side  term is bounded from below by the area of small necks. Indeed, 
\[
     \int_S |\nabla s|^2\,\mr d \mc H^2 \geq c d^3.
\]
This gives a contradiction. 
\end{proof}

\begin{proposition}\label{prop:demormation family}
Let $\Sigma$ be an embedded degenerate-stable minimal sphere. For every integer $m\geq 2$ and every $\delta>0$, there exists $\epsilon>0$ such that for any continuous family of embedded spheres
\[
 \Phi:X\longrightarrow\ms X,
\]
where $X$ is a finite simplicial complex, satisfying
\[
\mathbf F(|\Phi(x)|,m[\Sigma])<\epsilon
\]
and
\[
\mc H^2(\Phi(x))<m\mc H^2(\Sigma)
\]
for every $x\in X$, there exists a continuous deformation
\[
    H:X\times[0,1]\longrightarrow\ms X
\]
such that for all $x\in X, t\in[0,1]$,
\begin{itemize}
\item  $H(x,0)=\Phi(x)$.
\item  $\mc H^2(H(x,t))<m\mc H^2(\Sigma)$.
\item  $\mc H^2(H(x,1))\leq(m-1)\mc H^2(\Sigma)+\delta$.
\end{itemize}
\end{proposition}
\begin{proof}(Sketch.) 
We first stretch the metric as in Lemma \ref{lem:deform metric} to obtain $(S^3,g_\rho)$  such that $\Sigma$ is the unique embedded minimal sphere with area bounded by $m\mc H^2(\Sigma)$. Note that $g_\rho = g$ in a small neighborhood of $\Sigma$. Taking sufficiently small $\epsilon$, we can still have
\[
    \mc H^2(\Phi(x);g_\rho) <m \mc H^2(\Sigma).
\]
Under the metric $g_\rho$, the min-max width of the homotopy class (with maximum area less than $m\mc H^2(\Sigma)$) that contains $\Phi$ should be less than or equal to $(m-1)
\mc H^2(\Sigma)$. Hence there exists $H:X\times [0,1] \to \ms X$ such that 
such that for all $x\in X, t\in[0,1]$,
\begin{itemize}
\item  $H(x,0)=\Phi(x)$.
\item  $\mc H^2(H(x,t); g_\rho)< m\mc H^2(\Sigma)$.
\item  $\mc H^2(H(x,1); g_\rho)\leq(m-1)\mc H^2(\Sigma)+\delta$.
\end{itemize}
Note that $g_\rho\geq g$. Hence the $H$ is the desired map in $(S^3, g)$.
\end{proof}

\bibliographystyle{amsalpha}
\bibliography{minmax-5}
\end{document}